\documentclass[11pt,a4paper]{article}
\usepackage[T1]{fontenc}
\usepackage[utf8]{inputenc}
\usepackage{lmodern}
\usepackage[margin=25mm]{geometry}
\usepackage{microtype}
\usepackage{amsmath,amssymb}
\usepackage{graphicx,booktabs,tabularx,array}
\usepackage{enumitem}
\usepackage[font=small,labelfont=bf]{caption}
\usepackage[super,sort&compress]{natbib}
\usepackage{natmove}

\usepackage[section]{placeins}
\usepackage{xcolor}
\newif\ifanonymous
\ifdefined\AnonymousVersion\anonymoustrue\else\anonymousfalse\fi
\usepackage{hyperref}
\hypersetup{colorlinks=true,linkcolor=blue!45!black,citecolor=blue!45!black,urlcolor=blue!45!black,
  pdftitle={A Topological Study of Textile Structures. Part III: A Catalogue of Doubly Periodic Structures and Its Textile Interpretation},
  pdfauthor={Alexander Omelchenko and Vadim Meshkov}}

\newcommand{\ve}[2]{\texttt{ve#1,#2}}
\newcommand{\tn}[4]{\ensuremath{\mathrm{T}#1^{#2,#3}_{#4}}}

\newcommand{\Z}{\mathbb{Z}}
\newcommand{\suppone}{Supplement S1}
\graphicspath{{figures/}}

\title{A Topological Study of Textile Structures. Part III:\\
A Catalogue of Doubly Periodic Structures and Its Textile Interpretation}
\ifanonymous
  \author{}
  \date{}
  \hypersetup{pdfauthor={}}
\else
  \author{Alexander Omelchenko$^{1}$ \qquad Vadim Meshkov$^{2}$\\[4pt]
    \small $^{1}$Constructor University Bremen, Bremen, Germany\\
    \small $^{2}$Peter the Great St. Petersburg Polytechnic University, St. Petersburg, Russia\\[2pt]
    \small Corresponding author: \href{mailto:aomelchenko@constructor.university}{aomelchenko@constructor.university}}
  \date{}
\fi

\begin{document}
\maketitle

\begin{abstract}
Parts I and II proposed a classification of periodic textile structures independent of manufacturing technology. The present paper delivers the resulting illustrated catalogue of 217 doubly periodic diagrams through five crossings: nine motifs with two or three crossings and 208 entries with four or five crossings analysed in detail here. Each diagram records how threads continue across opposite sides of the repeat and which branch passes over at each crossing. Complete periodic maps and constructive descriptions have been obtained for all 208 entries. Exactly 18 admit projections with all thread paths straight in their recorded cells. Among the 99 ring-free entries with one thread direction, 97 contain a neighbouring pair whose ordinary closure over a common period is a non-split link. Twenty-three entries have documented textile or geometric correspondences. A chain-link geometry and a periodic lace ground based on the incomplete half stitch share the same interlacement. Five arrays of linked, individually unknotted rings and a mixed arrangement in which a ring interlocks with two thread families together have no established counterparts in the sources examined. A cross-index to the companion computational catalogue T-N8, covering crossing levels through eight, locates single jersey, garter stitch and European four-in-one mail. We show that four distinct thread directions require at least seven crossings per repeat and exhibit a realisation attaining this bound with straight paths in projection. The catalogue provides a common reference for the identification, comparison and reconstruction of periodic textile structures.
\end{abstract}


\section{Introduction}
\label{sec:introduction}

Parts I and II of this series set out a programme for a technology-independent classification of textile structures \cite{P1,P2}. Part I introduced their representation by diagrams on a torus, and Part II developed invariants for comparing them. Part II explicitly proposed compiling a catalogue of doubly periodic structures analogous to the classical knot and link tables (p.~822) \cite{P2}. The present paper delivers the illustrated catalogue envisaged there and develops its textile interpretation.

A weaving draft tells us which yarn is uppermost at each crossing; a bobbin-lace recipe tells us which threads to cross or twist. Plain weave and a periodic ground made with the cloth stitch provide an example of different descriptions of the same interlacement. Conversely, patterns with similar-looking loops can differ in the topological interactions between neighbouring threads, as the comparison of two looped patterns in Figure~\ref{fig:threads} demonstrates.

The structures studied here consist of threads, rings or both, with an arrangement repeated by two independent translations. Their topology records their connections and interlacing while allowing deformation without cutting the elements or passing them through one another. Identifying opposite sides of the repeat throughout the thickness of the textile layer represents it as a link in a thickened torus, $\mathbb{T}^{2}\times I$, where $I$ represents the thickness direction. Projection onto the torus gives a diagram. Its finite record specifies the edge connections, cyclic orders at crossings, over/under choices and translations between cells. Different cells, including oblique ones, can describe the same infinite structure.

Earlier tabulations of knots and links in the thickened torus provide benchmarks for the enumeration \cite{AM2014,AMT2018,AMT2020}. Bright and Kurlin introduced textile codes and a test for their realisability as links in the thickened torus, classifying oriented structures with one torus component subject to a non-separation condition up to code complexity five \cite{BRIGHT_KURLIN_2020}. Their complexity includes intersections with the identified cell boundaries as well as thread crossings. Diamantis, Lambropoulou and Mahmoudi formalised equivalence across periodic motifs \cite{DLM2026}, and Shimamoto et al. developed criteria for knittability based on defect propagation \cite{SHIMAMOTO2026}.

Geometric and crystallographic studies describe periodic weaves, chain-link nets, knitted patterns and linked rings \cite{OT2020,OT2022,OT2024_CHAIN,OT2024_BORRO,LIU2018}. Irvine and Ruskey modelled bobbin-lace grounds through operations on thread pairs \cite{IRVINE_RUSKEY}, while the MAE-gf collection provides published stitch recipes \cite{MAE_STITCHES,MAE_COUNTING}. A common index connecting these descriptions through complete periodic maps is the central aim of the present study.

The generation of torus projections and the comparison of their crossing assignments are described in a conference paper and a separate mathematical study \cite{EPTCS2026,MAPS}. Part III develops the structural analysis and textile interpretation of the resulting catalogue. The 217 drawings in \suppone\ comprise nine two- and three-crossing diagrams already illustrated in Part II and 208 diagrams with four and five crossings. For the latter, we classify the thread directions and occurrence of rings, investigate straight-path realisability and provide constructive descriptions. The analysis of the 99 ring-free entries with one overall thread direction distinguishes the topology of individual threads from that of neighbouring pairs. Of the 208 entries, 23 have documented textile or geometric correspondences; six without established counterparts receive detailed examination. Comparisons with a second electronic catalogue, T-N8 v1.0, which also admits interlacements formed by annular sums, locate single jersey, garter stitch and European four-in-one mail. We also establish a lower bound of seven crossings for four distinct thread directions and exhibit a straight-path realisation attaining it.

Section~\ref{sec:catalogue} explains the enumeration; Section~\ref{sec:reading} shows how to read a diagram as a textile repeat. Section~\ref{sec:structure} analyses structural properties, Section~\ref{sec:correspondences} establishes textile correspondences and Section~\ref{sec:unidentified} investigates entries awaiting identification. Section~\ref{sec:use} summarises the results.

\section{Enumeration of doubly periodic diagrams}
\label{sec:catalogue}

Part II proposed generating torus diagrams in order of increasing crossing number and using invariants to compare them (p.~822) \cite{P2}. The generation method was introduced in a conference paper \cite{EPTCS2026}, and the extended enumeration is described in a mathematical study available on arXiv \cite{MAPS}. The resulting projections provide a systematic starting point for the illustrations in \suppone. The nine two- and three-crossing diagrams were already illustrated in Part II (Figure~\ref{fig:small-catalogue}); the four- and five-crossing layers form the atlas analysed in detail here.

Consider one repeat of an interlacement and identify its opposite sides, as in Part I \cite{P1}. Erasing the over/under marks leaves a \emph{projection} on the torus: a four-valent map whose vertices are the crossings and whose edges are the thread segments joining them. Two permutations encode how the $4N$ branches at the crossings are paired into $2N$ edges and the cyclic order of the four branches at each crossing. Following opposite branches traces the components, while following the boundaries of the openings traces the faces. For a connected map with disc faces, Euler's formula for the torus, $N-2N+F=0$, gives $F=N$. The face count thus provides a combinatorial test for genus one.

The algorithm generates connected four-valent maps with this face count in which no edge joins a vertex to itself. It produces every projection in this class exactly once, up to relabelling and homeomorphisms of the torus, including orientation reversal, for arbitrary $N$ \cite{MAPS}. The first filter excludes projections that disconnect when two edges are cut: their networks consist of two parts joined by only two thread segments. The second requires each component of a multicomponent projection to meet the others at least twice. For each remaining projection, the algorithm considers the choices of the upper branch at every crossing. It excludes assignments permitting an immediate cancellation across a two-sided face: the same local strand passes above the other at both crossings, so the pair can be removed by a Reidemeister II move. It also requires every component of a multicomponent diagram to pass both over and under other components. These are the selection rules of the enumeration.

One projection can support several inequivalent crossing assignments. Table~\ref{tab:catalogue} relates the number of selected projections to the number of illustrated diagrams. Each of the 39 four-crossing and 169 five-crossing drawings matches a generated diagram. The comparison uses the torus Kauffman bracket, a polynomial obtained by resolving the crossings in all possible ways and recording the resulting closed curves \cite{P2,MAPS}. The normalised polynomial keys used in the tabulation record the number of essential state curves; the full winding bracket also records their winding directions. At $N=4$ and $N=5$, respectively, 40 and 170 keys remain after subtracting those in the earlier-level comparison library. At four crossings, 39 of these keys occur in the atlas. At five crossings, 167 occur, two of them in two entries each. The selected generator representatives of the four absent keys have certified reductions to fewer crossings. Thus the correspondence accounts for $40-1=39$ and $170-3+2=169$ drawings. The preprint also reports counts of polynomial keys through ten crossings \cite{MAPS}; these are counts of invariant values rather than counts of distinct topological structures.

\begin{table}[tbp]
\centering
\caption{The illustrated catalogue in its recorded cells. (a) Embedded projections admitted to crossing assignment after the projection filters, and indexed drawings in \suppone. (b) Distribution of the four- and five-crossing drawings by number of components in the selected cell.}
\label{tab:catalogue}
\begin{minipage}[t]{.44\textwidth}
\centering\small
\textbf{(a) Projections and drawings}\par\medskip
\begin{tabular}{rrr}
\toprule
$N$ & Projections & Drawings\\
\midrule
2 & 2 & 2\\
3 & 6 & 7\\
4 & 23 & 39\\
5 & 81 & 169\\
\midrule
All & 112 & 217\\
\bottomrule
\end{tabular}
\end{minipage}\hfill
\begin{minipage}[t]{.52\textwidth}
\centering\small
\textbf{(b) Torus components per drawing}\par\medskip
\begin{tabular}{rrrrrr}
\toprule
$N$ & 1 & 2 & 3 & 4 & Total\\
\midrule
4 & 18 & 16 & 4 & 1 & 39\\
5 & 71 & 78 & 18 & 2 & 169\\
\midrule
$4,5$ & 89 & 94 & 22 & 3 & 208\\
\bottomrule
\end{tabular}
\end{minipage}
\end{table}

The identifier \ve{N}{k} locates a drawing in \suppone: $N$ counts its displayed crossings and $k$ gives its position in that layer. The corresponding computational records specify the edge connections, cyclic orders, crossing choices and integer translations between cells. The normalised bracket keys distinguish 206 groups among the 208 four- and five-crossing entries. The two remaining pairs are separated by the divisibilities of the component winding vectors (the greatest common divisors of their two coordinates; Section~\ref{sec:reading}). Thus all 208 entries are distinct as links in their recorded tori, allowing changes of period basis and mirror reflection.

A separate question is the minimum number of crossings required by each link in its recorded torus. Minimality is certified for 52 entries, using the winding vectors, the surface theorem for reduced alternating diagrams \cite{BK2022}, or the ring enumeration of Section~\ref{sec:unidentified}. Four entries (\ve{4}{26}, \ve{5}{62}, \ve{5}{163} and \ve{5}{166}) admit verified annular decompositions, in which simpler interlacements occupy annular pieces joined along their boundaries. Although their atlas projections pass the two-edge-cut filter, diagram moves produce projections with such a cut. In particular, \ve{5}{62} reduces to a four-crossing diagram that is excluded by this filter. The verification records also document comparisons with earlier knot and link tables \cite{AM2014,AMT2018,AMT2020}.

\paragraph*{How entries are compared.}
An integral change of basis in the same translation lattice gives a different cell description of the same torus object. The Reidemeister moves on the torus preserve its link type. Reversing the orientation of the planar view together with all crossing heights corresponds to turning the fabric over; reversing only one gives a spatial mirror. Both catalogues use the same index for a structure and its mirror, and the comparison records whether reflection was required. Passing to a sublattice enlarges the repeat and may change the torus link even though the infinite textile is unchanged. The drawings \ve{4}{4}, \ve{4}{27} and \ve{4}{39} represent doubled cells of smaller repeats and retain their original indices. Textile correspondences are established by matching the full periodic maps or by explicit diagram moves, recording any change of cell \cite{DLM2026}.

\paragraph*{The companion electronic catalogue.}
T-N8 v1.0 (3 December 2026) was constructed by enumerating diagrams, applying reduction and diagram-move searches and comparing invariants. It retains annular sums and excludes recognised enlargements of smaller repeats. The release contains 38,693 computational classes at crossing levels through eight. Its address \tn{4}{1}{1}{11}, for example, denotes a four-crossing entry with one torus component and one unoriented thread direction. The final index runs across the entire crossing level; a zero second superscript indicates an arrangement containing only compact rings. The illustrated catalogue S1 provides the fixed corpus for the detailed textile analysis, while T-N8 also locates structures beyond that corpus.

The cross-index relates the 217 illustrated drawings to 214 distinct addresses among the 223 T-N8 entries through five crossings. The three doubled cells share the addresses of \ve{2}{1} (plain weave) and \ve{2}{2} (wire netting). Of the nine addresses without a separate S1 drawing, one occurs at four crossings and eight at five. Each of their selected T-N8 projections has a two-edge cut; the four-crossing example is single jersey. The cross-index records direct map matches, changes of cell, diagram reductions and assignments using the grouping of the T-N8 release.

\section{From a torus diagram to a textile repeat}
\label{sec:reading}

The catalogue represents each periodic structure by a finite diagram. To interpret it as a textile, we need to follow the threads through successive cells and understand the choice of repeat.

\begin{figure}[!htbp]
\centering
\includegraphics[width=\textwidth]{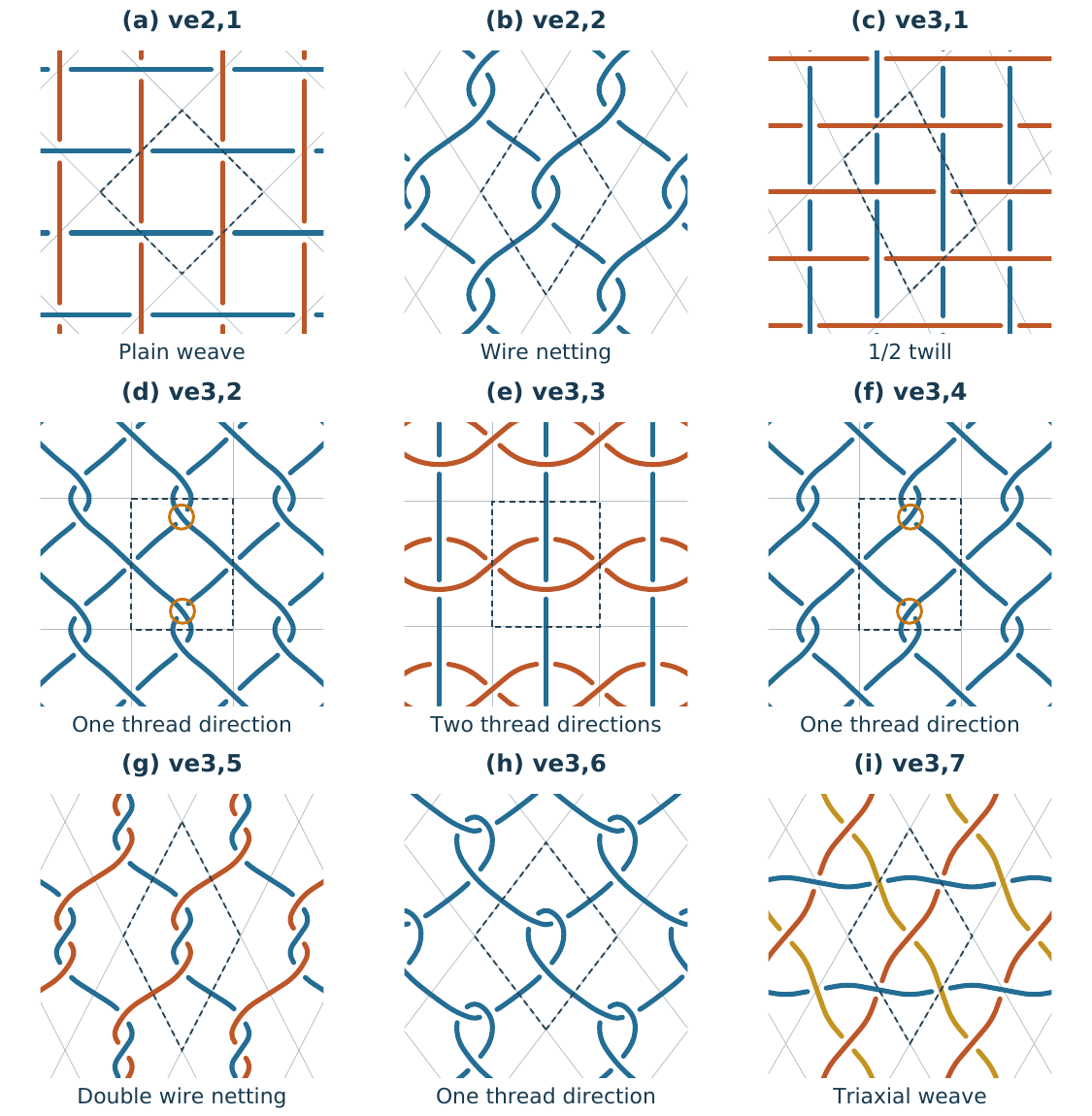}
\caption{The nine two- and three-crossing entries, redrawn as repeated patches from the atlas diagrams (cf. Part II, Figure~13 \cite{P2}). Dashed outlines mark the recorded cells. Colours distinguish torus components. Amber circles in (d,f) indicate the two crossings with different over/under choices in the displayed alignment.}
\label{fig:small-catalogue}
\end{figure}

A strand leaving one side of the cell continues at the corresponding point on the opposite side, as specified by the identifying translation. At a crossing it follows the opposite branch; a white gap marks the underpassing branch. Repeating these rules reconstructs the infinite arrangement. In \suppone\ and Supplement S2, thin black lines show the period lattice. Dashed outlines mark selected cells in Figure~\ref{fig:small-catalogue}, and shaded parallelograms mark them in Figure~\ref{fig:examples}. The supplements print the indices \ve{4}{7} and \texttt{vew8,48} as $\mathrm{ve}_{4,7}$ and $\mathrm{vew}_{8,48}$. Colours distinguish the closed components obtained on the torus after the sides are identified. Several segments of the same colour can belong to a single torus component, which, when followed through the repeated cells, gives a periodic family of physical threads or rings. The direction of a thread means its net direction of travel through the cells, rather than the direction of each local segment.

Figure~\ref{fig:small-catalogue} redraws the nine structures illustrated in Part II (Figure~13) \cite{P2}. Five are familiar: plain weave, \ve{2}{1}; wire netting, \ve{2}{2}, identified with a chain-link pattern in Section~\ref{sec:correspondences}; $1/2$ twill, \ve{3}{1}; double wire netting, \ve{3}{5}; and triaxial weave, \ve{3}{7}. The other four, \ve{3}{2}, \ve{3}{3}, \ve{3}{4} and \ve{3}{6}, illustrate further interlacements with one or two overall thread directions. In particular, \ve{3}{2} and \ve{3}{4} have the same underlying projection, but the over/under choices at the two circled crossings distinguish their interlacements.

\begin{figure}[!htbp]
\centering
\includegraphics[width=.91\textwidth]{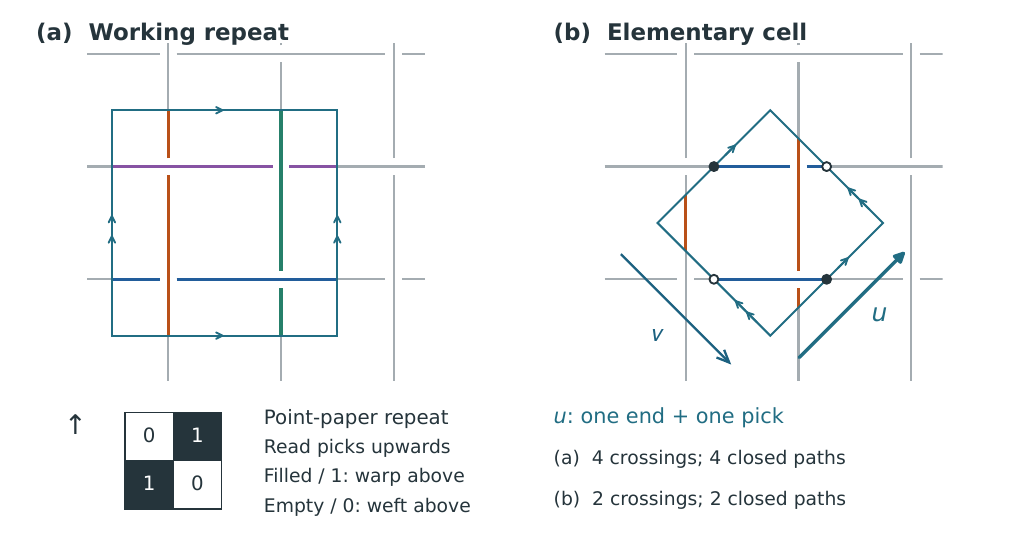}
\caption{Plain weave: (a) rectangular working repeat, recorded as \ve{4}{39}, with four crossings and four torus components; (b) elementary oblique cell, recorded as \ve{2}{1}, with two crossings and two components. Opposite sides are identified by translation. The period $u$ advances by one end and one pick, while $v$ advances by one end and retreats by one pick. Colours distinguish torus components. In the point-paper repeat, a filled square (1) denotes a warp-over crossing and an empty square (0) a weft-over crossing.}
\label{fig:plain}
\end{figure}

For plain weave, the conventional rectangular working repeat contains two warp ends and two picks, giving four crossings and four closed components on the torus (Figure~\ref{fig:plain}a). The point-paper repeat records the alternating warp-over and weft-over passages. The same arrangement is preserved by diagonal shifts through one end and one pick. Choosing the two diagonal periods gives the smaller oblique cell in Figure~\ref{fig:plain}b, recorded in the atlas as \ve{2}{1}, with two crossings and two torus components. Both cells describe the same infinite weave.

The elementary translation lattice of plain weave has three sublattices of index two, each giving a cell of twice the area. Doubling either of the diagonal periods gives the two-component description recorded as \ve{4}{4}; the third sublattice gives the rectangular four-component repeat of Figure~\ref{fig:plain}a, recorded as \ve{4}{39}. More generally, changing the basis of a fixed translation lattice preserves the area and the number of torus components, whereas enlarging the cell can change both. The smaller cell provides a compact description of the interlacement, while the rectangular repeat is convenient for recording a weaving draft.

For a biaxial weave on an orthogonal grid, with one warp--weft crossing at each grid point, the smallest rectangular point-paper repeat follows from the translation lattice. Measure horizontal distance in warp ends and vertical distance in picks. Let $(a,b)$ and $(c,d)$ generate the full lattice of integer shifts preserving the over/under pattern. The elementary cell contains $D=|ad-bc|>0$ crossings. The smallest rectangular repeat has
\[
   \frac{D}{\gcd(|b|,|d|)}\ \text{ends}
   \qquad\text{and}\qquad
   \frac{D}{\gcd(|a|,|c|)}\ \text{picks},
\]
with $\gcd(0,k)=k$ for $k>0$. Indeed, a horizontal period combines the two shifts with integer coefficients $r,s$ satisfying $rb+sd=0$. The smallest nonzero horizontal displacement has magnitude $D/\gcd(|b|,|d|)$; interchanging the coordinates gives the vertical period. The number of squares in the rectangular point-paper repeat is consequently $D^2/(\gcd(|b|,|d|)\gcd(|a|,|c|))$. For plain weave, the shifts $(1,1)$ and $(1,-1)$ give $D=2$ and a two-by-two repeat. For $1/2$ twill, the shifts $(1,1)$ and $(0,3)$ give $D=3$ and a three-by-three repeat. Thus three crossings in the elementary torus cell suffice to record all nine squares of the conventional twill draft.

For an arbitrary periodic structure, let $u$ and $v$ be the translations defining its recorded cell. Choose an orientation on a torus component and follow it once. A passage to the neighbouring cell in the direction of $u$ contributes $+1$ to the first coordinate, and a passage in the opposite direction contributes $-1$; the analogous counts for $v$ give the second coordinate. Their sums define the winding vector
\begin{equation}
 h_i=(p_i,q_i)\in\Z^2.
 \label{eq:winding}
\end{equation}
In the infinite arrangement, one traversal ends at the starting point translated by $p_i u+q_i v$. For the diagonal basis of Figure~\ref{fig:plain}b, the weft winding vector is $(1,1)$ because $u+v$ advances by two ends; the warp winding vector is $(1,-1)$ because $u-v$ advances by two picks. These vectors are expressed in the basis $(u,v)$, not in the end-and-pick coordinates used above. A nonzero winding vector gives an infinite thread, which may bend or turn within its period. Parallel nonzero winding vectors define one thread direction; reversing the orientation changes $h_i$ to $-h_i$ and leaves that direction unchanged.

The full vector in Eq.~\eqref{eq:winding} is important when following a particular physical thread. Write $h_i=d h_0$, where $h_0$ is primitive (its integer coordinates have greatest common divisor one) and $d>1$. In the recorded lattice, translation by the step corresponding to $h_0$ takes a physical thread to another thread represented by the same torus component. Successive steps cycle through $d$ such threads; only after $d$ steps does the translation return the original thread to itself. For example, in Figure~\ref{fig:small-catalogue}d and f, translating by one vertical cell period takes a blue thread to its neighbouring copy, whereas two periods return it to itself. The component has winding multiplicity two, as does one component of the two-direction structure in panel (e). A nonprimitive winding occurs in 74 of the 208 four- and five-crossing entries. The full displacement $h_i$, rather than just its primitive direction $h_0$, determines the longitudinal period used to examine a single thread.

When $h_i=(0,0)$, the path in the infinite arrangement returns to its starting point and forms a compact ring. One torus component then represents a periodic family of separate rings; a one-component diagram can therefore describe chain mail.

The winding vectors identify the physical elements and their directions. To understand the topology of their interlacement, we must also examine the shape of an isolated thread or ring and the interaction between neighbouring elements. Section~\ref{sec:structure} studies these two aspects separately.

\section{Structural organisation of the atlas}
\label{sec:structure}

\begin{figure}[!htbp]
\centering
\includegraphics[width=\textwidth]{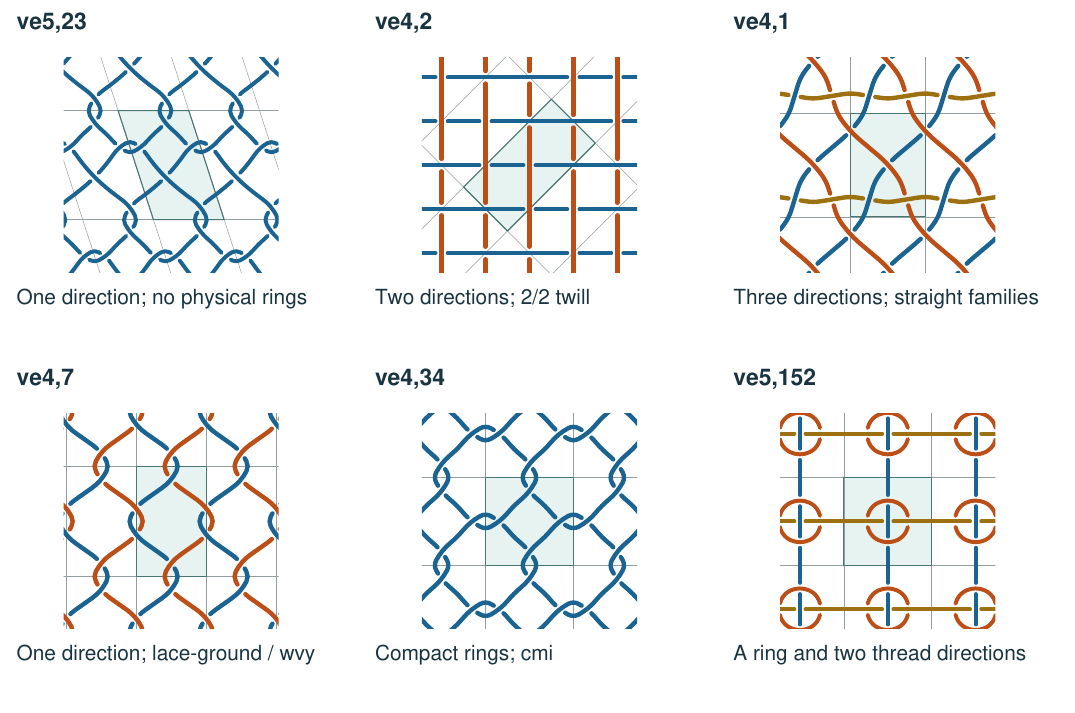}
\caption{Six entries illustrating the structural range of the catalogue. The diagrams retain the atlas crossing data; one repeat cell is shaded in each. Colours distinguish torus components, so several physical threads may have the same colour. The one-direction examples (\ve{5}{23} and \ve{4}{7}) have different thread paths and neighbour interactions. Entry \ve{4}{34} has one torus component but represents a periodic family of compact rings. The textile identifications indicated for \ve{4}{7} (\textit{wvy}) and \ve{4}{34} (\textit{cmi}) are explained in Section~\ref{sec:correspondences}.}
\label{fig:examples}
\end{figure}

Following individual yarns through their repeats gives a first way to organise the catalogue. A yarn may turn back on itself, cross a neighbouring yarn several times, or pass through a ring. Table~\ref{tab:directions} classifies the 208 four- and five-crossing entries by their physical elements and thread directions. Nearly half of the atlas (99 entries) consists entirely of infinite threads advancing in one overall direction, illustrating the variety of interlacements possible within a single directional family. In total, 190 entries contain only infinite threads, and 18 contain at least one family of compact rings. Figure~\ref{fig:examples} illustrates these different arrangements.

\begin{table}[tbp]
\centering
\caption{Physical elements and thread directions in the illustrated atlas. Directions are determined by parallel classes of nonzero winding vectors. A physical ring has zero winding. The five structural categories are disjoint and exhaust the atlas.}
\label{tab:directions}
\begin{tabular}{lrrr}
\toprule
Elements in the periodic arrangement & $N=4$ & $N=5$ & Total\\
\midrule
Infinite threads, one direction & 20 & 79 & 99\\
Infinite threads, two directions & 12 & 63 & 75\\
Infinite threads, three directions & 2 & 14 & 16\\
Compact rings only & 2 & 5 & 7\\
Rings and infinite threads & 3 & 8 & 11\\
\midrule
All entries & 39 & 169 & 208\\
\bottomrule
\end{tabular}
\end{table}

\subsection*{Woven diagrams and straight thread paths}

In a point-paper draft, each warp end meets each pick once. More generally, we can ask whether all yarn paths, viewed from above, can be made straight while preserving their interlacement. The yarns still rise and fall through the thickness of the fabric. We require a regular projection in which distinct paths do not overlap and crossings occur two at a time. A straight path on the torus is then a simple closed geodesic. This gives a precise geometric question that can be studied separately from the form of the yarns in space.

Compare the two smallest examples in Figure~\ref{fig:small-catalogue}. Plain weave has two families that can be drawn as straight lines. In wire netting, all wires advance in the same overall direction, but each winds around its neighbours. Orient two neighbouring wires along that direction. Looking down on the fabric, assign a crossing the sign $+1$ if the ordered directions of its upper and lower branches form a positively oriented pair (the shorter turn from the upper to the lower direction is anticlockwise), and $-1$ otherwise. This sign depends on both branch directions and their relative heights. Following one wire over its neighbour and back under it reverses both the local transverse movement and the over/under relation. The two crossings therefore have the same sign. Straight parallel lines do not cross, so the signed count obstructs straightening this pair.

The thread directions first tell us how many crossings are unavoidable. Two torus components with winding vectors $h_i$ and $h_j$ must meet in projection at least $|\det(h_i,h_j)|$ times. Summing over distinct components gives
\begin{equation}
 B=\sum_{i<j}|\det(h_i,h_j)|,\qquad N\geq B.
 \label{eq:bound}
\end{equation}
Changing the basis of the period cell preserves $B$. The elementary plain-weave cell has $B=2$. In the triaxial weave each pair of directions contributes one crossing, giving $B=3$. Exactly 18 of the 208 atlas entries attain the bound. For each we have also constructed a straight-line representative of its interlacement. Ten have two thread directions and eight have three. The constructions establish straight-path realisability, and the bound establishes crossing minimality in the recorded cell.

\begin{figure}[!htbp]
\centering
\includegraphics[width=.84\textwidth]{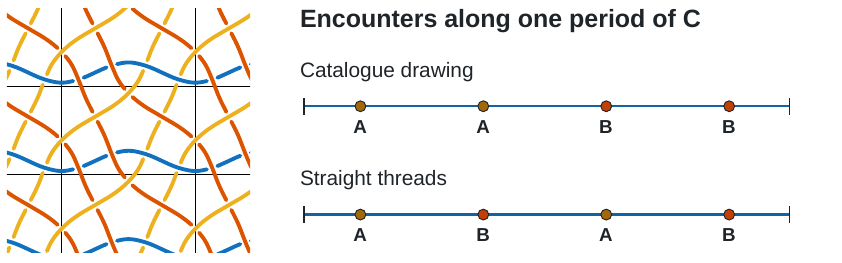}
\caption{A crossing-minimal three-direction diagram that cannot be realised with all paths straight (\texttt{vew8,48}, Supplement S2, p.~8). On the left, follow a blue thread $C$ past the two oblique families. On the right, the labels record the cyclic order of encounters in the displayed diagram and the order required for straight threads with the same windings. The marks show order only.}
\label{fig:geodesic-example}
\end{figure}

A companion illustrated weaving series of 256 diagrams through eight crossings is given in Supplement S2; its relation to the general catalogue is discussed in Section~\ref{sec:correspondences}. One of its three-direction diagrams, \texttt{vew8,48} (Figure~\ref{fig:geodesic-example}), illustrates why attaining the crossing bound is not sufficient for straightening a diagram. Two oblique threads $A$ and $B$ meet four times per cell, and a third thread $C$ meets each of them twice. Following $C$ through its period gives the cyclic order $A,A,B,B$. Each oblique thread winds twice in the direction transverse to $C$. If all three paths were straight, each pair of crossings on $C$ would be half a period apart, so the two pairs would alternate, giving $A,B,A,B$. The displayed diagram is crossing-minimal ($N=B=8$), yet its crossing order rules out a straight drawing of that projection. Even allowing the crossing order to change by diagram moves, the winding bracket distinguishes the link from every over/under assignment on straight lines with these windings.

The wire-netting test extends to any pair of distinct physical threads, including translated copies of the same torus component. Orient the threads, retain their relative positions and add the signs of their mutual crossings. A Reidemeister II move adds or removes two crossings with opposite signs, while a Reidemeister III move preserves the sign of each encounter. For parallel threads, count over their smallest common period; a nonzero sum excludes straight parallel paths. For nonparallel threads, count all encounters of the chosen infinite threads. Two straight lines in different directions meet exactly once, so a sum of absolute value greater than one excludes such a realisation. This test detects 157 entries: 93 with one thread direction, 57 with two and seven with three.

Of the remaining ring-free entries not yet accounted for, one (\ve{5}{108}) has a winding vector three times a primitive vector, which cannot occur for a simple closed straight path. For each of the other 14, the winding bracket differs from that of every possible regular straight-line diagram with the corresponding windings. All three obstructions are preserved by diagram moves. Compact rings also cannot have nondegenerate straight paths. Consequently, exactly 18 of the 208 entries admit regular projections with all thread paths straight, even when the diagrams are allowed to change within their recorded tori. We call these the \emph{straight-family entries}.

\begin{figure}[!htbp]
\centering
\includegraphics[width=67mm]{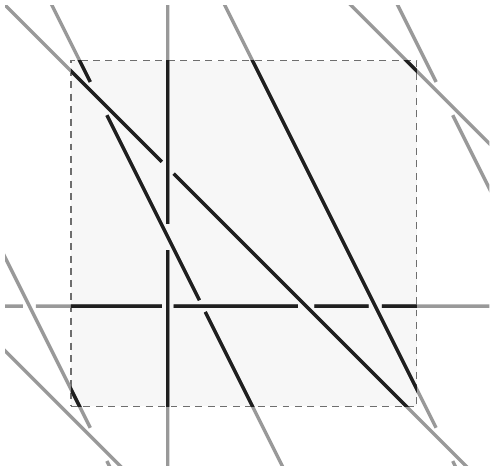}
\caption{Four thread directions in a seven-crossing repeat (\tn{7}{4}{4}{5256}, T-N8 v1.0). The dashed square encloses one repeat. The horizontal yarn crosses the steeper diagonal twice, passing over it once and under it once. Each other pair of directions meets once.}
\label{fig:four-directions}
\end{figure}

Table~\ref{tab:directions} stops at three directions. How small can a repeat be with four? Choose one primitive winding vector for each of the four directions. There are only three possible nonzero pairs of parities (odd--even, even--odd and odd--odd). Two of the chosen vectors therefore have the same parities, so their determinant is even and, because their directions differ, nonzero. Their corresponding components require at least two crossings. Each of the other five pairs requires at least one. Thus $N\geq7$, and achieving seven crossings is possible only when one pair of directions accounts for two crossings and each of the other five pairs for one. Figure~\ref{fig:four-directions} shows a straight weave attaining this minimum.

\subsection*{Rings and their neighbours}

A ring can be linked to another ring or to a continuous yarn. For two physical elements, at least one of which is a compact ring, the linking number is half the signed sum of their mutual crossings; the sum is finite even when the other element is an infinite thread. In 17 of the 18 entries containing rings, at least one such pair has nonzero linking number. In the remaining entry (\ve{5}{152}), a ring interlocks with two thread families together and comes free when either family is removed (Section~\ref{sec:unidentified}). Table~\ref{tab:mechanisms} summarises the classification of the ring-containing and ring-free entries.

\begin{table}[tbp]
\centering
\caption{Classification of the 208 four- and five-crossing entries by straight-path realisability and ring interactions. The three ring-free classes distinguish straight-family entries from the two successive groups of obstructions to straight paths.}
\label{tab:mechanisms}
\begin{tabular}{lrrr}
\toprule
Class & $N=4$ & $N=5$ & Total\\
\midrule
\multicolumn{4}{l}{\emph{Ring-free entries (190)}}\\
All threads straightenable & 7 & 11 & 18\\
Not straight: signed crossing obstruction & 24 & 133 & 157\\
Not straight: winding or bracket obstruction & 3 & 12 & 15\\
\addlinespace
\multicolumn{4}{l}{\emph{Entries containing rings (18)}}\\
A ring linked to another element & 5 & 12 & 17\\
Collective ring interlocking & 0 & 1 & 1\\
\midrule
All entries & 39 & 169 & 208\\
\bottomrule
\end{tabular}
\end{table}

\subsection*{What happens when neighbouring threads are isolated?}

Consider the 99 ring-free entries whose threads share one net direction. We first ask whether a single thread has any knotting of its own. Remove its neighbours and follow it over its full longitudinal period. Identifying the two ends of the strip containing this period gives an annular diagram, drawn around a central hole. In space an auxiliary axis through the hole, perpendicular to the plane of the annular drawing, preserves the periodic setting. The isolated thread winds once around this axis. Forgetting the axis gives an ordinary closed knot. Thus we can examine both the ordinary knot type and any additional knotting associated with the periodic setting.

In 90 entries every isolated thread can be straightened in its own period. Five entries contain a thread whose ordinary closure is a trefoil, the knot type obtained by joining the ends of an overhand knot. In four others, the ordinary closure is an unknot but the isolated thread cannot be straightened while the periodic axis is retained. The first two rows of Figure~\ref{fig:threads} illustrate the latter case (\ve{5}{23}) and the trefoil case (\ve{5}{27}). The analysis covers all 116 torus components across the 99 entries.

\begin{figure}[!htbp]
\centering
\includegraphics[width=\textwidth]{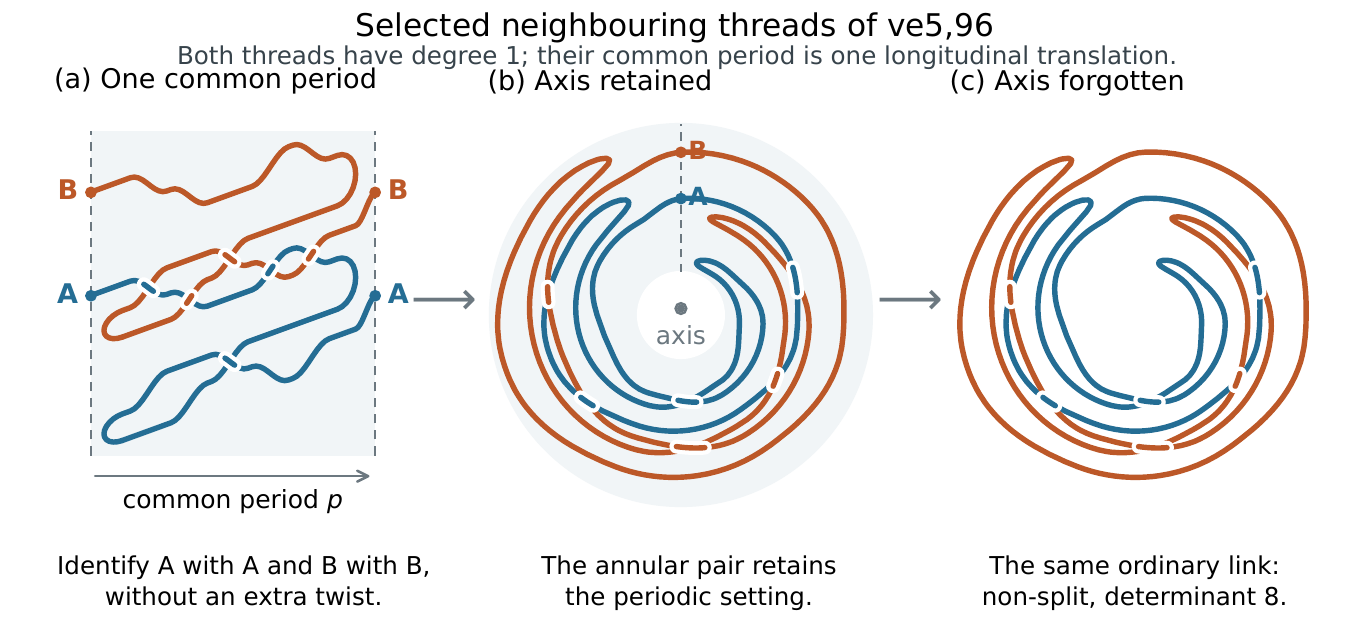}
\caption{Common-period closure of a neighbouring pair in \ve{5}{96}. (a) The ends A/A and B/B are identified by the longitudinal translation $p$, with zero additional twist. (b) The annular diagram retains the auxiliary axis perpendicular to the plane. (c) Forgetting the axis gives an ordinary two-component link with determinant 8. The six crossing passages are unchanged. Both threads have primitive winding (degree one, $d=1$ in Section~\ref{sec:reading}), so one longitudinal translation is their common period.}
\label{fig:closure}
\end{figure}

\begin{figure}[!htbp]
\centering
\includegraphics[width=.92\textwidth]{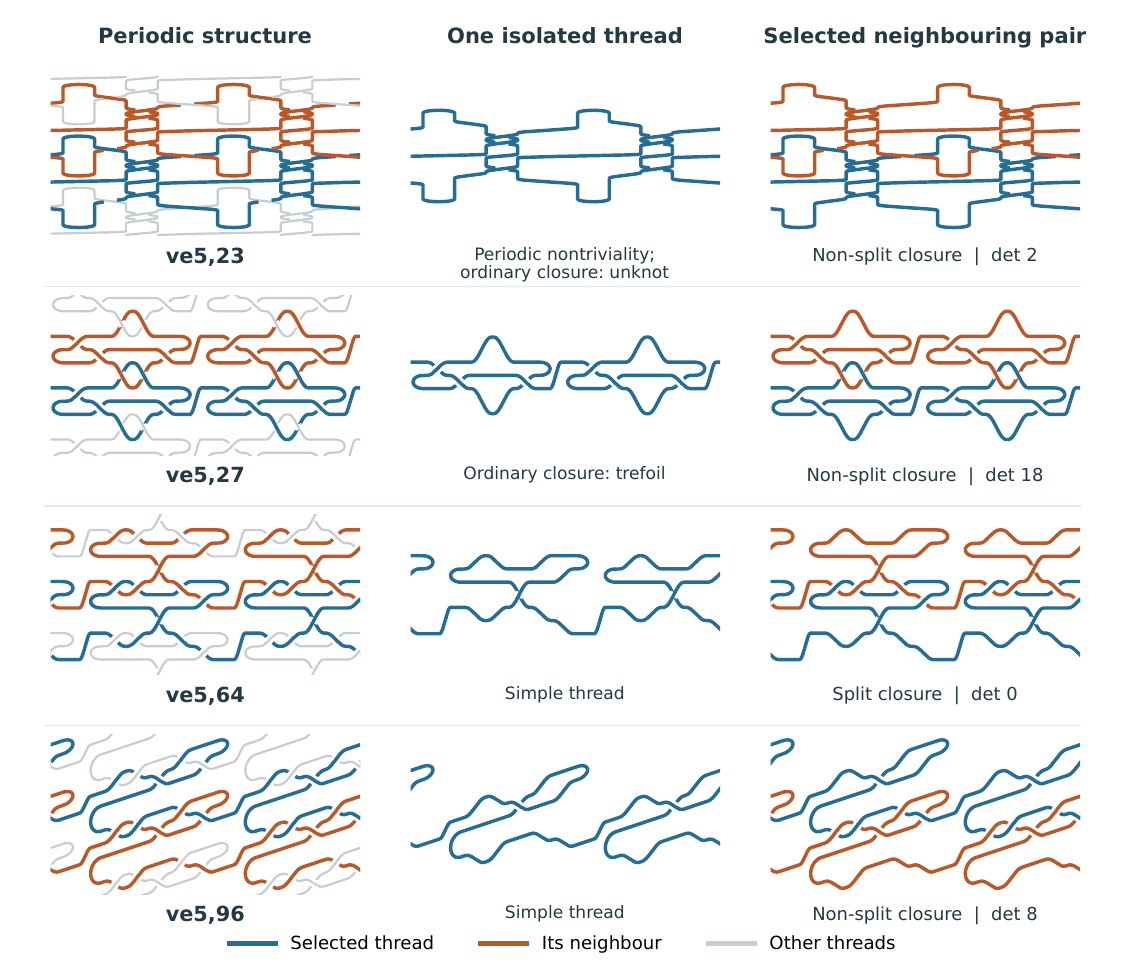}
\caption{Individual-thread complexity and neighbour interaction for \ve{5}{23}, \ve{5}{27}, \ve{5}{64} and \ve{5}{96}, from top to bottom. Each row shows a two-period patch of the structure, one isolated blue thread, and that thread with its selected orange neighbour. Other threads are light grey. The paths are drawn in coordinates aligned with their common direction. The labels give the isolated-thread type and the determinant of the ordinary pair closure, constructed as in Figure~\ref{fig:closure}.}
\label{fig:threads}
\end{figure}

Next we ask whether two neighbouring threads remain interlocked when the other threads are removed. Take a strip long enough for both threads to complete a whole number of periods, using the shortest such length. Identify the corresponding ends of the strip without adding a twist to the two threads. The resulting annular diagram retains their crossings and the periodic identification. Filling in its central hole (forgetting the axis) gives an ordinary two-component link, as in Figure~\ref{fig:closure}. If the two closed components cannot be separated into disjoint balls, their closure is non-split. We use this ordinary link test to distinguish interlocking of two threads from knotting of either thread alone.

We examined every pair of distinct physical threads that meet in the displayed projection of each entry, identifying pairs related by a common translation. In 97 of the 99 entries at least one pair has a non-split ordinary closure. This is established by its nonzero link determinant $|\Delta_L(-1)|$, where $\Delta_L$ is the one-variable Alexander polynomial: a split link has determinant zero. In the two remaining entries (\ve{4}{26} and \ve{5}{64}), the diagrams of all the examined pairs simplify to disjoint essential circles even with the periodic axis retained.

These two exceptions exhibit different interactions when more threads are kept. Entry \ve{4}{26} admits a forward construction (see below). Although its pairs separate, three successive transverse copies of its thread cannot be reduced to three disjoint core circles of the annulus: their annular bracket, which retains the central hole, has eight nonzero terms instead of one. In the crossed-loop pattern \ve{5}{64}, by contrast, groups of two, three and four successive transverse copies simplify to disjoint essential circles by explicit Reidemeister moves in the annulus. This suggests a different way of investigating looped textiles: increasing the number of neighbouring threads retained in a comparison. The finite-group calculations and reduction sequences are documented in the verification records.

Knitted structures are commonly described by the shapes and connections of their loops \cite{SPENCER}. The bottom two rows of Figure~\ref{fig:threads} illustrate why the interaction of whole threads is also informative. The isolated threads straighten in both patterns, yet the selected neighbours separate in the crossed-loop model (\ve{5}{64}) and their ordinary closure is non-split in the second pattern (\ve{5}{96}). The distinction is revealed by following the threads over a common period rather than examining the local loop shape alone.

\subsection*{How to reconstruct a repeat}

\begin{figure}[!htbp]
\centering
\includegraphics[height=50mm]{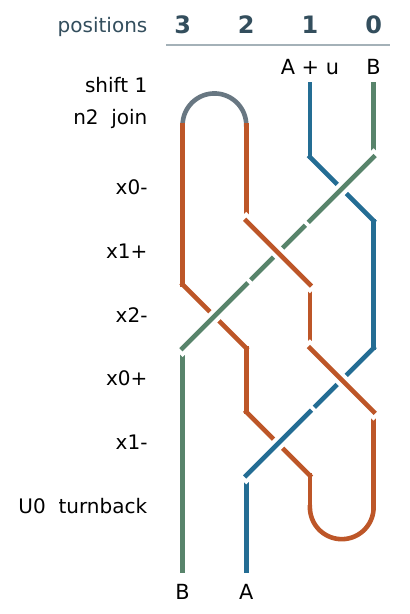}
\caption{A constructive row description of \ve{5}{66} from the word \texttt{2| U0 x1- x0+ x2- x1+ x0- n2 shift 1}. Operations are read upwards, and the four positions are numbered from right to left. \texttt{U0} introduces two connected strands in a lower turn ($\cup$); \texttt{xj+} and \texttt{xj-} exchange positions $j$ and $j+1$, with the lower-numbered incoming strand above for \texttt{+} and below for \texttt{-}. \texttt{n2} joins two strands at positions 2 and 3 in an upper turn ($\cap$). The labels at the top and bottom specify the shifted periodic join; $u$ is the transverse period.}
\label{fig:row-word}
\end{figure}

Read Figure~\ref{fig:row-word} from bottom to top as a drawing instruction. Start with two strands. Draw a U-shaped turn to bring two more connected segments into the row, then exchange adjacent segments five times, choosing which passes over at each exchange. Join the indicated pair at the top with a return bend. Finally connect the remaining ends to the next copy of the row, shifted by one position. Tracing the joins recovers the ring and the continuing threads of \ve{5}{66}. The short word in the caption encodes these operations.

In a forward strip, all threads can be oriented so that they advance strictly along a common period coordinate. Such a braid-like diagram needs only adjacent exchanges and periodic joins. Braid descriptions are available for 131 entries, including the wire netting of Figure~\ref{fig:small-catalogue}b. The remaining 77 comprise 18 entries containing rings, which cannot be represented by forward strips because closed rings cannot advance monotonically, and 59 ring-free entries for which no forward description has been exhibited. Row descriptions, allowing turns as in Figure~\ref{fig:row-word}, are recorded for all 77 and for 114 of the forward entries: 191 in total. Of these, 190 reproduce the atlas maps directly and one gives the recorded link after diagram moves. The other 17 entries have forward descriptions only in the present collection. Every one of the 208 entries therefore has at least one constructive description.

More specialised instructions use operations familiar in textile work. A model in which two pairs of threads meet at each node of a diamond lattice gives 21 entries using standard bobbin-lace operations. Allowing independent choices of the upper branch at each crossing in this model gives 53. In another model, straight transverse threads cross longitudinal threads that may exchange places between successive transverse passes, an operation analogous to the exchange of warp ends in leno weaving. This gives 46 entries, including all 18 straight-family entries. The free-choice lace model and the model with straight transverse threads share 17 entries, so their union accounts for 82 of the 131 forward-strip entries. These descriptions provide alternative ways of reconstructing and comparing interlacements; Section~\ref{sec:correspondences} connects them with published textile patterns and recipes.

\section{Correspondences with textile descriptions}
\label{sec:correspondences}

A weaving draft, a lace recipe and a geometric model can each be translated into a complete periodic map. Comparing these maps gives the descriptions a common catalogue address and identifies the mirrors or changes of repeat that connect them. Mirror forms matter in such comparisons. The bracket distinguishes 197 of the 208 entries from their mirrors; the remaining 11 have explicit mirror symmetries of their full maps. With the same period-cell comparison but with mirror forms counted separately, the 208 entries represent $2\cdot197+11=405$ classes.

\paragraph*{Woven structures.}
For the ten two-direction straight-family entries, Table~\ref{tab:woven} gives the interlacement as a rectangular point-paper draft. Each filled square places the warp above the weft. The catalogue index treats the two thread families and the two faces symmetrically. Thus a $1/3$ twill can also be read as a $3/1$ twill. Identifying mirror forms also gives the same index to the two directions of the twill diagonal (S and Z).

\begin{table}[tbp]
\centering\small
\caption{Two-direction straight-family entries and their woven readings. The binary drafts reproduce the atlas maps; conventional readings use the weave terminology of Sondhelm and Watson \cite{SONDHELM,WATSON}. The five-thread corkscrew attribution is provisional. The point-paper column shows the rectangular repeat, with warp ends along the columns, picks read upwards and filled squares denoting warp over weft ($1$).}
\label{tab:woven}
\begin{tabularx}{\textwidth}{lX>{\centering\arraybackslash}m{23mm}}
\toprule
Atlas entry & Woven reading & Weaving draft\\
\midrule
\ve{4}{2} & $2/2$ twill & \raisebox{-.45\height}{\includegraphics[width=19mm,height=10mm,keepaspectratio]{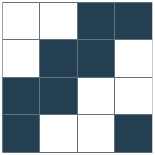}}\\[2.2pt]
\ve{4}{4} & Plain weave, cell of index two & \raisebox{-.45\height}{\includegraphics[width=19mm,height=10mm,keepaspectratio]{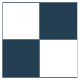}}\\[2.2pt]
\ve{4}{13} & $1/3$ twill & \raisebox{-.45\height}{\includegraphics[width=19mm,height=10mm,keepaspectratio]{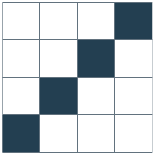}}\\[2.2pt]
\ve{4}{38} & $2/2$ warp rib & \raisebox{-.45\height}{\includegraphics[width=19mm,height=10mm,keepaspectratio]{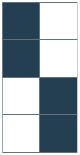}}\\[2.2pt]
\ve{4}{39} & Plain weave, a different cell of index two & \raisebox{-.45\height}{\includegraphics[width=19mm,height=10mm,keepaspectratio]{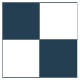}}\\[2.2pt]
\ve{5}{4} & Five-thread pattern with two adjacent lifts and step two; corkscrew name tentative & \raisebox{-.45\height}{\includegraphics[width=19mm,height=10mm,keepaspectratio]{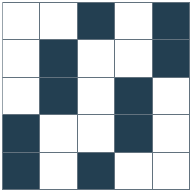}}\\[2.2pt]
\ve{5}{6} & $2/3$ twill & \raisebox{-.45\height}{\includegraphics[width=19mm,height=10mm,keepaspectratio]{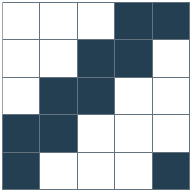}}\\[2.2pt]
\ve{5}{15} & $1/4$ twill & \raisebox{-.45\height}{\includegraphics[width=19mm,height=10mm,keepaspectratio]{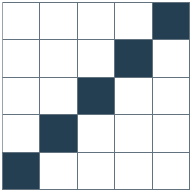}}\\[2.2pt]
\ve{5}{29} & $1/1/1/2$ twill & \raisebox{-.45\height}{\includegraphics[width=19mm,height=10mm,keepaspectratio]{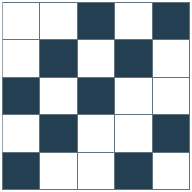}}\\[2.2pt]
\ve{5}{76} & Five-thread satin, step two (step three in a reflected convention) & \raisebox{-.45\height}{\includegraphics[width=19mm,height=10mm,keepaspectratio]{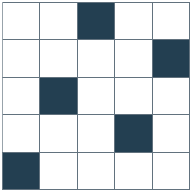}}\\[2.2pt]
\bottomrule
\end{tabularx}
\end{table}

For a twill, the diagonal translations discussed in Section~\ref{sec:reading} give a smaller torus cell than the rectangular working repeat. The latter is used in Table~\ref{tab:woven} so that ends and picks can be read directly. The warp-rib reading of \ve{4}{38} agrees with Sondhelm's illustration (Section~4.2.2.1, Figure~4.4(a)) \cite{SONDHELM}: the draft has two warp ends and four picks, with successive picks working in pairs. Interchanging the thread families gives the corresponding weft rib. For \ve{5}{4}, the binary pattern is established, while the five-thread corkscrew attribution remains provisional; Watson's treatment of odd-thread corkscrews (pp.~90--92) provides the terminology but does not establish this particular name \cite{WATSON}.

The eight straight-family entries with three directions are \ve{4}{1}, \ve{4}{25}, \ve{5}{1}, \ve{5}{3}, \ve{5}{69}, \ve{5}{70}, \ve{5}{79} and \ve{5}{81}. Entry \ve{5}{79} is a variation on the three-crossing triaxial weave (Figure~\ref{fig:small-catalogue}i): doubling one thread gives its periodic map. The two threads of the doubled pair pass the other two families in the same way.

The companion weaving series (Supplement S2) contains 256 \texttt{vew} drawings through eight crossings. The general catalogue contains 21 straight-family entries through five crossings: the 18 classified in Section~\ref{sec:structure}, together with \ve{2}{1}, \ve{3}{1} and \ve{3}{7}. Seventeen of these have a counterpart in the \texttt{vew} series, 16 by exact map isomorphism and one (\texttt{vew5,9} and \ve{5}{69}) by a Reidemeister III move and reflection. In these small layers the series contains exactly the straight-family entries left after removing two enlarged plain-weave cells (\ve{4}{4}, \ve{4}{39}) and two doubled-thread arrangements (\ve{4}{38}, \ve{5}{79}). In the latter, adjacent parallel threads from distinct torus components have identical passages at the transverse threads. This describes the observed selection through five crossings; the example in Figure~\ref{fig:geodesic-example} shows the broader structural range of the series.

\paragraph*{Bobbin lace.}
A bobbin-lace ground can be described by operations on two pairs of threads at each interaction node, as in the model of Irvine and Ruskey \cite{IRVINE_RUSKEY}. We use the symbol $c$ for crossing the middle two threads (left over right), and $l$ and $r$ for twisting the left and right pairs respectively (right over left within the chosen pair). The operation $t=lr=rl$ twists both pairs and contributes two crossings. The words are read from bottom to top in our drawings; left and right refer to the incoming positions in that view. These conventions fix the mirror comparison in Table~\ref{tab:lace}. A stitch word specifies local operations; the arrangement of the stitches and the periodic connections between them specify a ground.

We place the standard $c,l,r,t$ words on a diamond lattice, using either one repeated stitch or two stitches in the three index-two cells of the one-stitch lattice, with four or five crossings per cell. The periodic connections determine the complete map. This model gives exactly 21 atlas entries, seven at four crossings and 14 at five crossings. These are precisely the alternating, ring-free entries with a recorded forward-strip description. Twelve of the 21 have published words in the MAE-gf collection (Many Attractive Examples for GroundForge). Six have named stitches in its stitch catalogue \cite{MAE_STITCHES}; Table~\ref{tab:lace}a lists one verified published word for each. Eight further words, found in the listing of stitches and its examples of twists between stitches \cite{MAE_COUNTING}, realise six other entries (Table~\ref{tab:lace}b).

\begin{table}[tbp]
\centering\small
\caption{Published stitch recipes and their verified periodic realisations. (a) Selected named words from the MAE-gf stitch catalogue \cite{MAE_STITCHES}. (b) Eight published words for six further entries \cite{MAE_COUNTING}. For the upward working direction and crossing convention in the text, ``same'' reproduces the atlas drawing up to an orientation-preserving spatial correspondence, ``mirror'' gives its spatial mirror, and ``both'' denotes the achiral case. The names refer to local stitches; the correspondences refer to their specified periodic grounds.}
\label{tab:lace}
\textit{(a) Named stitch recipes}\par\smallskip
\begin{tabularx}{\textwidth}{llXl}
\toprule
Entry & Word & Published stitch name & Parity\\
\midrule
\ve{4}{29} & \texttt{cct} & Double-crossed tulle stitch & Same\\
\ve{4}{39} & \texttt{ctc} & Cloth stitch & Both\\
\ve{4}{32} & \texttt{ctr} & Asymmetrical half stitch & Mirror\\
\ve{4}{7} & \texttt{ccrr} & Incomplete half stitch & Both\\
\ve{4}{36} & \texttt{crcr} & Simplified mock three pair stitch & Both\\
\ve{5}{116} & \texttt{crrcr} & Mock three pair stitch & Same\\
\bottomrule
\end{tabularx}
\par\medskip
\textit{(b) Published words for six further entries}\par\smallskip
\begin{tabularx}{\textwidth}{lXl}
\toprule
Entry & Published word & Parity\\
\midrule
\ve{5}{2} & \texttt{crclc} & Mirror\\
\ve{5}{10} & \texttt{ccrrc} & Mirror\\
\ve{5}{17} & \texttt{crrrc} & Mirror\\
\ve{5}{120} & \texttt{ctrc} & Same\\
\ve{5}{120} & \texttt{cctc} & Mirror\\
\ve{5}{130} & \texttt{crct} & Mirror\\
\ve{5}{130} & \texttt{crcrc} & Same\\
\ve{5}{168} & \texttt{ccrcc} & Mirror\\
\bottomrule
\end{tabularx}
\end{table}

The cloth-stitch ground illustrates how to read the table. Repeating \texttt{ctc} on the specified lattice gives plain weave in one of its doubled cells (\ve{4}{39}). A weaving draft and a lace recipe thus give independent descriptions of the same periodic interlacement.

\paragraph*{Chain-link geometry and lace.}
Figure~11 of O'Keeffe and Treacy \cite{OT2022} presents the chain-link patterns \textit{wvx} and \textit{wvy}, using the three-letter structure symbols of the Reticular Chemistry Structure Resource (RCSR) notation. We reconstructed their projected paths, crossing passages and periodic connections from the published figure. The two-crossing model \textit{wvx} matches \ve{2}{2}, the wire netting of Figure~\ref{fig:small-catalogue}b; its index-two enlargement gives the spatial mirror of \ve{4}{27}.

\begin{figure}[!htbp]
\centering
\includegraphics[width=.94\textwidth]{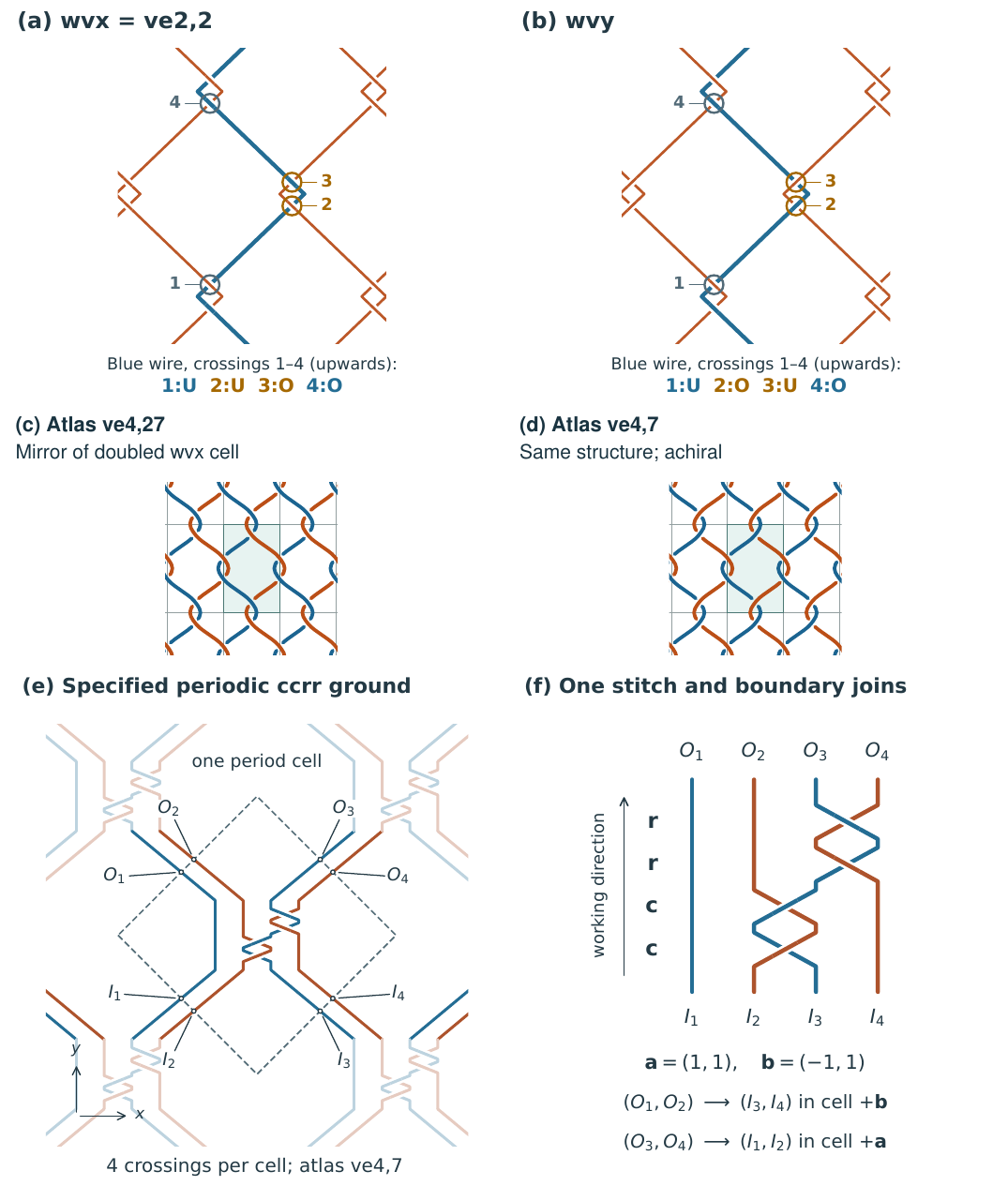}
\caption{Geometric chain-link patterns \cite{OT2022} and a periodic lace ground in the atlas. (a,b) The \textit{wvx} and \textit{wvy} models are drawn in matching zigzag views. The numbered crossings and the numbered U/O positions follow the blue wire upwards: \textit{wvx} has sequence UUOO and \textit{wvy} UOUO, where U denotes under and O over. Amber circles mark the two differing passages. (c,d) Atlas correspondences: the primitive \textit{wvx} matches \ve{2}{2}, and enlargement of its cell by index two gives the spatial mirror of the displayed \ve{4}{27}; \textit{wvy} matches \ve{4}{7}. (e,f) The specified periodic \texttt{ccrr} ground, its marked cell, stitch and boundary joins with periods $u=(1,1)$ and $v=(-1,1)$ (labelled $\mathbf a$ and $\mathbf b$ in panel (f)). It gives the same \ve{4}{7} map. Colours in (c--f) distinguish torus components.}
\label{fig:wv}
\end{figure}

The four-crossing \textit{wvy} matches \ve{4}{7}. Following a wire gives the alternating under/over sequence UOUO, and the reconstructed geometry has the orthorhombic layer symmetry $pban$ indicated in the source. The differing sequences UUOO for \textit{wvx} and UOUO for \textit{wvy} illustrate how a similar zigzag geometry can have a different interlacement. Its full map has an explicit mirror symmetry. Independently, the periodic ground obtained by repeating \texttt{ccrr}, the incomplete half stitch, matches the same entry. Figure~\ref{fig:wv}(e,f) specifies the stitch, the repeat cell and the connections needed to reproduce this ground. Thus
\begin{equation}
\textit{wvy}\quad\longleftrightarrow\quad\text{\ve{4}{7}}\quad\longleftrightarrow\quad
\text{the specified periodic \texttt{ccrr} ground}.
\label{eq:wvy}
\end{equation}
Starting with the wire geometry, the common index leads to a lace recipe. Starting with the recipe, it identifies the geometric pattern and the boundary joins of this particular ground.

\paragraph*{Periodic ring systems.}
Of the seven atlas entries consisting entirely of compact rings, two have four crossings: \ve{4}{22} and \ve{4}{34}. Both have exact correspondences with published coordinate models. Entry \ve{4}{34} matches the periodic ring structure \textit{cmi} of O'Keeffe and Treacy \cite{OT2020} and model~22 in the numerical chain-mail corpus accompanying their later study \cite{OT2024_CHAIN}. Entry \ve{4}{22} matches the mirror of model~9 of that corpus. The label \textit{cmj} is a provisional attribution based on symmetry; the coordinates of the earlier \textit{cmj} model have not been independently matched. The verified model number~9 identifies the arrangement unambiguously.

Model~13 of the same corpus matches the mirror of an index-two cover of \ve{4}{22}. The enlarged cell contains eight crossings rather than four and, after reflection, records the same infinite arrangement of rings. The five other ring-only atlas entries are examined in Section~\ref{sec:unidentified}.

\paragraph*{Knitted fabrics and European four-in-one mail.}
The intermeshing loops of single jersey give a four-crossing repeat in the model \textit{wvs} of O'Keeffe and Treacy \cite{OT2022}. Its projection has a two-edge cut, which explains why this diagram was excluded by the atlas filter. The model has the T-N8 address \tn{4}{1}{1}{11}. The atlas entry \ve{4}{26}, with address \tn{4}{1}{1}{9}, also has four crossings and one thread direction, but admits a forward-strip description without turnbacks. Section~\ref{sec:structure} shows that three successive threads of \ve{4}{26} cannot separate in the annular comparison. By contrast, groups of two, three and four successive jersey courses reduce to disjoint essential circles by explicit moves with the periodic axis retained. In this test jersey behaves like the geometrically reconstructed crossed-loop pattern \ve{5}{64}. The two four-crossing structures are also distinguished by their winding brackets.

The garter-stitch model \textit{wvz} \cite{OT2022} matches \tn{8}{2}{1}{16770}. Its recorded eight-crossing cell comprises two torus components with one net thread direction, corresponding to the alternating knit and purl courses of the model. Comparing the three index-two cells of each of the 39 four-crossing atlas maps also rules out all $3\cdot39=117$ doubled cells as descriptions of this model.

The European four-in-one mail model \textit{cmk} described by Liu et al.\ \cite{LIU2018} has a different eight-crossing cell, with two torus components representing compact rings. Each ring links four neighbours. The recorded linking signs of opposite neighbours are opposite. For coherently oriented translates of a single ring $K$, translation invariance and symmetry of the linking number give
\[
\operatorname{lk}(K,K+v)=\operatorname{lk}(K-v,K)=\operatorname{lk}(K,K-v).
\]
Opposite translates in a one-ring repeat must therefore have equal linking signs. This explains why the examined four-in-one mail model needs its two-ring repeat. Its T-N8 address is \tn{8}{2}{0}{13331}. The map comparisons for garter stitch and four-in-one mail preserve both torus orientation and crossing heights.

\paragraph*{Summary of textile identifications.}
Table~\ref{tab:identification} accounts for the identification status of all 208 entries. Twenty-three have documented textile or geometric correspondences. The twelve entries with published lace words include the plain-weave entry \ve{4}{39}, already counted among the nine woven drafts; \ve{4}{7}, which also matches \textit{wvy}, is counted among the remaining eleven lace entries. The exact coordinate match of \ve{4}{22} is included among the ring systems independently of its provisional \textit{cmj} attribution. Three further entries have provisional textile attributions: the five-thread corkscrew (\ve{5}{4}), the crossed-loop textile reading (\ve{5}{64}) and the doubled-thread triaxial arrangement (\ve{5}{79}). Their geometries and constructions are established, while their conventional textile identifications remain open. Six further entries, including the five ring-only diagrams at five crossings and the mixed collective-interlocking motif, are examined in the next section.

\begin{table}[tbp]
\centering\small
\caption{Identification status of the 208 four- and five-crossing entries. The documented groups are disjoint counting groups. All entries have constructive descriptions.}
\label{tab:identification}
\begin{tabularx}{\textwidth}{lXr}
\toprule
Status / group & Atlas entries & Count\\
\midrule
\multicolumn{3}{l}{\textit{Documented textile or geometric correspondences}}\\
Woven drafts & \ve{4}{2}, \ve{4}{4}, \ve{4}{13}, \ve{4}{38}, \ve{4}{39}, \ve{5}{6}, \ve{5}{15}, \ve{5}{29}, \ve{5}{76} & 9\\
Published lace words & \ve{4}{7}, \ve{4}{29}, \ve{4}{32}, \ve{4}{36}, \ve{5}{2}, \ve{5}{10}, \ve{5}{17}, \ve{5}{116}, \ve{5}{120}, \ve{5}{130}, \ve{5}{168} & 11\\
Chain-link geometry & \ve{4}{27} & 1\\
Ring models & \ve{4}{22}, \ve{4}{34} & 2\\
\multicolumn{2}{l}{Documented total} & 23\\
\midrule
Provisional attributions & \ve{5}{4}, \ve{5}{64}, \ve{5}{79} & 3\\
Selected candidates & \ve{5}{18}, \ve{5}{58}, \ve{5}{89}, \ve{5}{152}, \ve{5}{157}, \ve{5}{160} & 6\\
Other described entries & & 176\\
\midrule
\multicolumn{2}{l}{All entries} & 208\\
\bottomrule
\end{tabularx}
\end{table}

\section{What the unidentified entries reveal}
\label{sec:unidentified}

The catalogue also describes arrangements for which a published counterpart has not been established. Two groups deserve particular attention because they show different ways in which rings interact with their neighbours. The first comprises the five ring-only entries at five crossings; the second consists of the mixed entry in which a ring interlocks with two thread families together (Table~\ref{tab:mechanisms}).

\begin{figure}[!htbp]
\centering
\includegraphics[width=\textwidth]{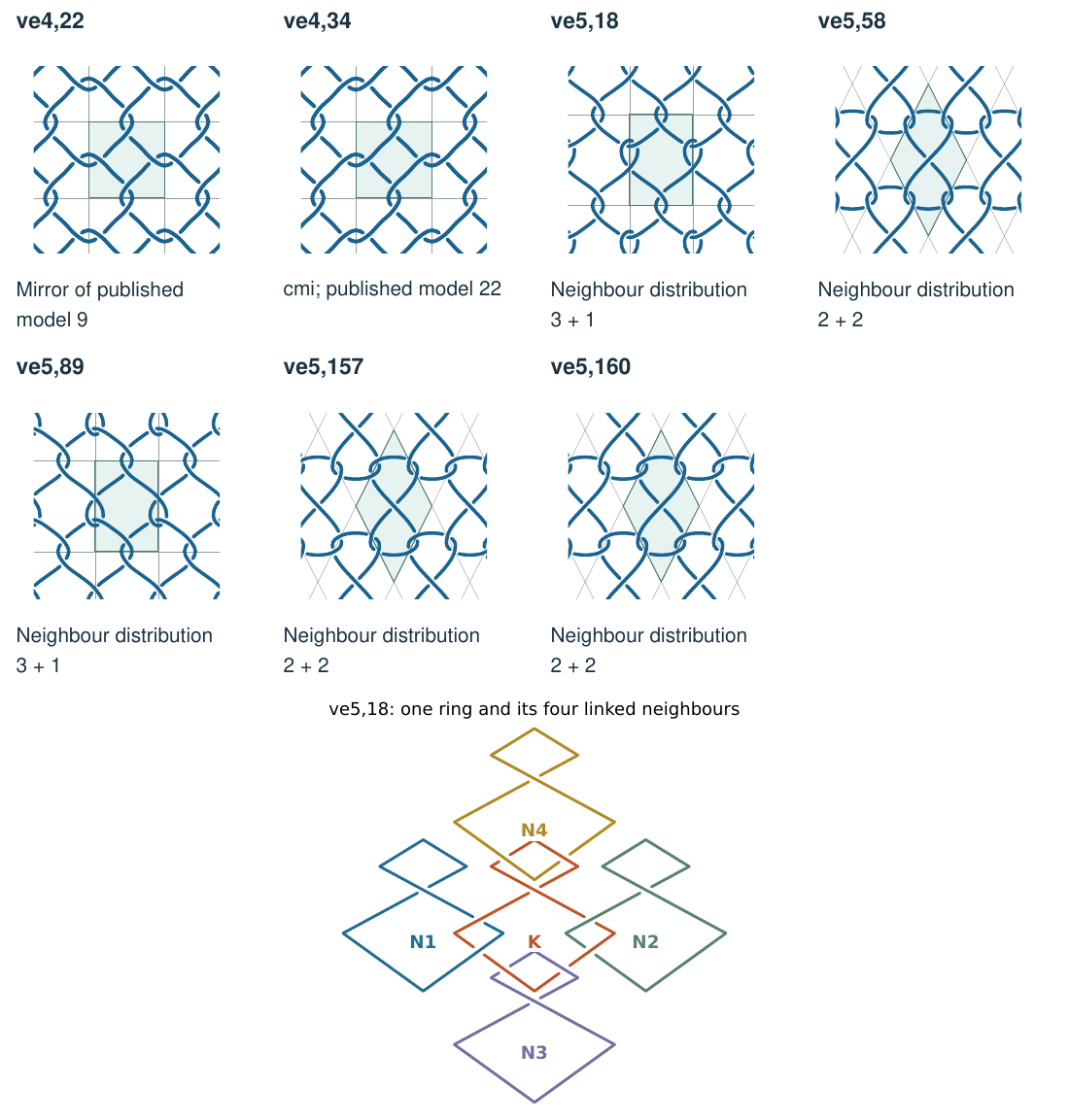}
\caption{The seven ring-only entries of the atlas, each with one ring per recorded cell. The first two entries have exact published coordinate correspondences. The five entries at $N=5$ each have one ring self-crossing in the displayed projection. The lower detail shows the verified polygonal realisation of \ve{5}{18}, with one physical ring $K$ and its four linked translates N1--N4 in different colours.}
\label{fig:rings}
\end{figure}

\paragraph*{Periodic ring structures.}
The five ring arrays each contain one unknotted ring per cell, linked to four neighbouring rings with linking-number magnitude one. Their displayed projections each have one self-crossing per ring. Although the individual rings are all unknotted, their periodic arrangements differ (Figure~\ref{fig:rings}). The lower detail shows how a polygonal ring in \ve{5}{18} meets its four translated neighbours; the reconstructed paths and crossing data reproduce the atlas map.

The two known four-crossing entries have no ring self-crossing in their displayed projections. The five-crossing drawings have two visible lobes, which are parts of one ring. Either three neighbours are associated with one lobe and one with the other, or the distribution is two and two. The signs in Table~\ref{tab:rings} refer to linking numbers with neighbours, rather than to individual crossings. Reversing the orientation of the ring and all its translates leaves these numbers unchanged; spatial reflection reverses all their signs. The last two entries have the same linking signs and lobe distribution, but opposite self-crossing signs in the displayed projections. The mirror of \ve{5}{157} has four positive linking signs and therefore differs from \ve{5}{160}. The bracket invariants distinguish the two entries, including when mirror forms are identified.

\begin{table}[tbp]
\centering\small
\caption{The seven ring-only entries. Linking signs are the linking numbers with the four neighbouring rings, oriented coherently by translation. The last two columns describe the displayed projections.}
\label{tab:rings}
\begin{tabularx}{\textwidth}{lccX}
\toprule
Entry & Linking signs & Lobe distribution & Projection information\\
\midrule
\ve{4}{22} & $+,+,+,+$ & -- & No self-crossing\\
\ve{4}{34} & $+,+,-,-$ & -- & No self-crossing\\
\ve{5}{18} & $+,+,-,-$ & $3+1$ & One positive self-crossing\\
\ve{5}{58} & $+,+,-,-$ & $2+2$ & One positive self-crossing\\
\ve{5}{89} & $-,-,-,-$ & $3+1$ & One negative self-crossing\\
\ve{5}{157} & $-,-,-,-$ & $2+2$ & One negative self-crossing\\
\ve{5}{160} & $-,-,-,-$ & $2+2$ & One positive self-crossing\\
\bottomrule
\end{tabularx}
\end{table}

Four linked neighbours require at least eight mutual crossings along a selected ring, since each neighbour must meet it at least twice. Each mutual crossing belongs to two rings, so at least $8/2=4$ crossings are needed per cell. The neighbour translations generate both directions of the recorded lattice. An exhaustive four-crossing search, without the original projection filters, leaves three candidates with the required winding and neighbour pattern: the two known ring arrangements in Table~\ref{tab:rings}, counting the mirror of \ve{4}{22} separately. Their brackets differ from those of the five ring arrays at $N=5$. All five therefore require five crossings in their recorded tori. The verification records include the proof that a four-crossing candidate has disc faces and the details of the search.

\FloatBarrier

\begin{figure}[!htbp]
\centering
\includegraphics[width=\textwidth]{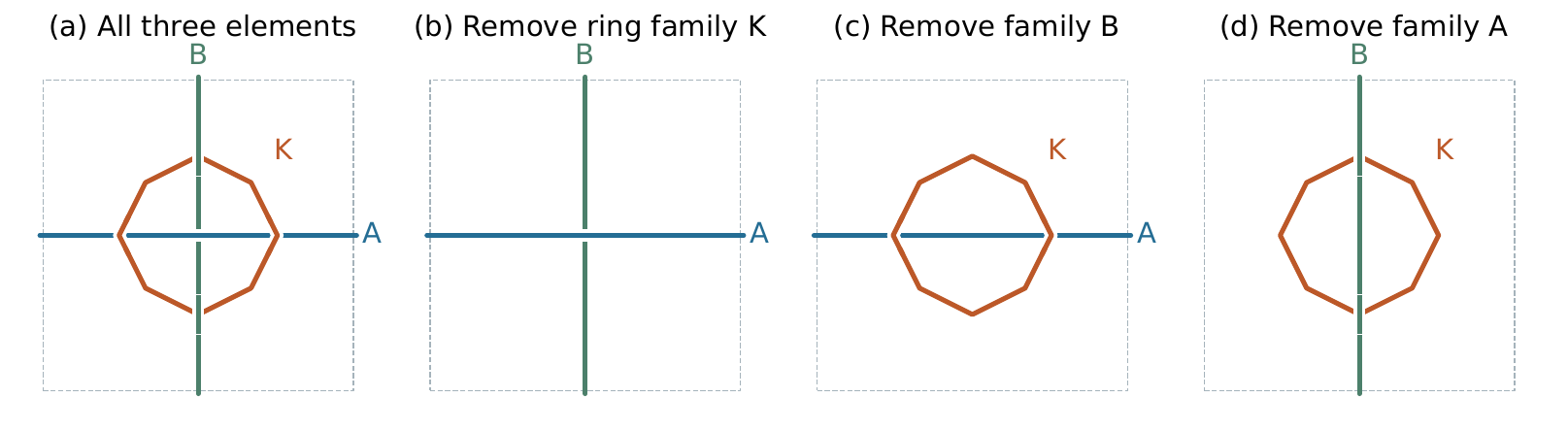}
\caption{A coordinate model of \ve{5}{152} and its three deletions. Blue $A$ lies above green $B$; the orange ring lies above $A$ at both encounters and below $B$ at both encounters. Each panel is repeated by the recorded translations, and a deletion removes the corresponding periodic family. The dashed boundary indicates the cell; opposite sides are paired by translation. Removing the rings leaves two separate thread layers. Removing $B$ allows the rings to move above $A$; removing $A$ allows them to move below $B$.}
\label{fig:collective}
\end{figure}

\paragraph*{Collective interlocking.}
Entry \ve{5}{152} combines two families of straight infinite threads, $A$ and $B$, in separate layers, with a periodic family of rings $K$. At their crossing, $A$ passes above $B$. Each ring passes above $A$ at both encounters and below $B$ at both encounters. These four ring--thread encounters, together with the crossing of $A$ and $B$, give five crossings per cell (Figure~\ref{fig:collective}).

Removing either thread family frees the rings: without $B$ the rings can rise above $A$, and without $A$ they can drop below $B$. The projected rings are disjoint, so these movements can be made simultaneously on all their translates. Removing the rings leaves the two thread families in their original layers.

To see why a ring cannot be separated from both threads together, retain one ring and the two straight threads that meet it. Close each thread, far from the ring, by a rectangular return path in its own layer. The resulting six-crossing diagram is the standard diagram of the Borromean rings: $A$ lies over $B$, $B$ over $K$, and $K$ over $A$, with every pair of closed curves unlinked. If the original ring could be enclosed in a ball disjoint from the two infinite threads, the return paths could be chosen outside that ball, and the ring would be split from the closed pair. A separate unknotted circle contributes a factor $\delta=-(a^2+a^{-2})$ to the ordinary Kauffman bracket, with the unknot assigned value one. At $a=e^{\pi i/4}$ this factor vanishes, whereas the bracket of the closed model has absolute value 16, the determinant of the Borromean rings. The ring therefore cannot be separated from both threads together. In this arrangement, rings provide a topological connection between two layers of straight threads that do not interlace with each other, even though no ring is linked with an individual thread.

\begin{figure}[!htbp]
\centering
\includegraphics[width=.96\textwidth]{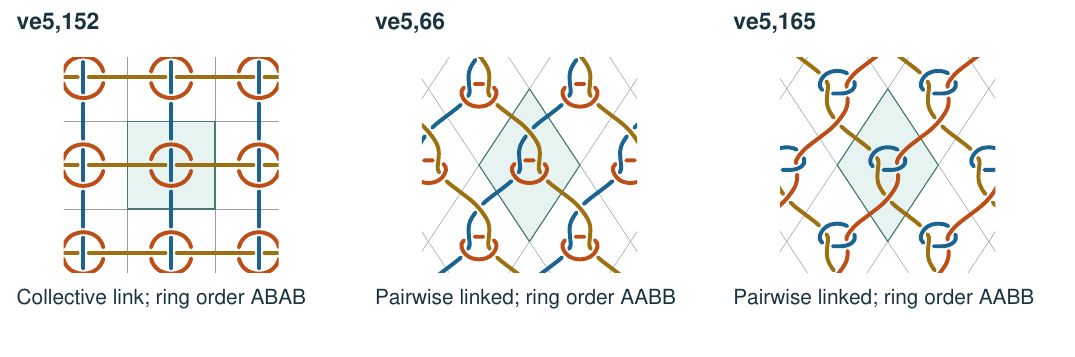}
\caption{Three entries combining a ring with two directions of infinite threads. Entry \ve{5}{152} exhibits collective interlocking. In \ve{5}{66} and \ve{5}{165}, the ring has linking-number magnitude one with each of the two threads. The encounter order refers to a traversal of the ring in these particular projections. The crossing data are retained from the atlas; one repeat cell is shaded in each diagram.}
\label{fig:mixed}
\end{figure}

Two other mixed entries, \ve{5}{66} and \ve{5}{165}, also combine two noninterlaced thread layers with a ring, but in both cases the ring links each thread individually with linking-number magnitude one. Reorienting a thread may change its linking sign. Even the product of the two ring--thread linking numbers and the sign of the crossing between the threads, which is independent of the three chosen orientations, is the same ($+1$ in the displayed forms). The brackets distinguish these two entries even when mirror images are identified. Following the ring in the displayed diagrams gives the encounter order $ABAB$ in \ve{5}{152}, and $AABB$ in \ve{5}{66} and \ve{5}{165} (Figure~\ref{fig:mixed}). Thus the comparison with the collective example involves the projected placement of the ring as well as the crossing heights.

The five ring arrays and the mixed arrangement give six specific structures for further identification. We compared them with 24 numerical chain-mail models and 14 coordinate models from the Borromean study of O'Keeffe and Treacy \cite{OT2024_CHAIN,OT2024_BORRO}. The 38 models contain rings only, whereas the collective example includes infinite threads. Among the 14 Borromean models, 13 have no neighbours with nonzero pairwise linking and one has two per ring; each of our five ring arrays has four. Comparisons with the chain-mail models use the supplied periods and, where needed, specified enlarged cells. No counterpart for the six arrangements was established in these sets.

\section{Conclusions}
\label{sec:use}

The illustrated catalogue of 217 periodic diagrams fulfils the programme set out in Parts I and II and makes its results available for textile comparison. In the 208 four- and five-crossing entries, exactly 18 admit straight thread paths in projection in their recorded cells; the remaining entries either contain rings or exhibit topological obstructions to straight paths. Beyond these layers, four distinct thread directions require at least seven crossings per cell, and a straight-path realisation attains this bound. Constructive descriptions are available for every one of the 208 entries.

The comparison distinguishes the topology of individual yarns from the topology of their interactions. In 97 of the 99 ring-free entries with one net thread direction, at least one pair of neighbours has a non-split ordinary common-period closure. The looped patterns \ve{5}{64} and \ve{5}{96} (Figure~\ref{fig:threads}) illustrate why local appearance alone cannot settle this question. Rings add another possibility: an element may interlock with two families of threads together without being linked with either individually.

Twenty-three of the 208 entries have documented textile or geometric correspondences. The common index identifies, for example, the same interlacement in a published chain-link geometry and in the periodic incomplete-half-stitch ground. The cross-index to T-N8 also locates single jersey, garter stitch and European four-in-one mail. To find a structure in the catalogue, choose a repeat, record its crossings and the joins across its sides, and compare the resulting map with the recorded entries. The crossing count, thread directions and presence of rings narrow the search before the complete comparison. The companion electronic catalogue also locates diagrams at six to eight crossings.

The catalogue describes thread paths and their topological interactions. Material properties such as yarn stiffness and friction, and the choice of manufacturing process, require further information. For such investigations the catalogue supplies explicit, reproducible arrangements, including the five ring arrays and the collective ring--thread structure for which a published counterpart has yet to be established.

\section*{Acknowledgements}
During the preparation of this work, the authors used ChatGPT (OpenAI) and Claude (Anthropic) to assist with language editing, code verification and data organisation. After using these tools, the authors reviewed and edited the content as needed and take full responsibility for the content of the publication.

\section*{Supplementary materials and data availability}
\label{sec:data-availability}

\suppone\ gives the 217 illustrated diagrams through five crossings with their original \texttt{ve} indices. Supplement S2 gives the separate 256-entry \texttt{vew} weaving catalogue through eight crossings. Both PDF catalogues are included as ancillary files accompanying this preprint.

The underlying computational data and verification records, including the complete periodic maps and constructive descriptions of the 208 four- and five-crossing entries, the catalogue cross-indices, the T-N8 v1.0 tables through eight crossings, and the supporting verification code, are available from the corresponding author on reasonable request. The earlier enumeration \cite{MAPS} reports aggregate polynomial-key counts for levels six through ten, rather than a list of topologically distinct representatives.

\bibliographystyle{SageV}
\bibliography{references}
\end{document}